\pdfoutput=1
\documentclass[a4paper,11pt]{article}
\usepackage[T1]{fontenc}
\usepackage{lmodern}
\usepackage{microtype}
\usepackage[margin=2.7cm]{geometry}
\usepackage{amssymb,amsthm,mathtools}
\usepackage{dsfont}
\usepackage{graphicx}
\usepackage{enumitem}
\usepackage{placeins}
\usepackage{xurl}
\usepackage{authblk}

\usepackage[
backend=biber,
maxnames=10,
giveninits=true,
style=numeric-comp,
sorting=nyt,
sortcites=true,
doi=true,
url=true,
isbn=true,
eprint=false,
]{biblatex}
\AtBeginBibliography{\emergencystretch=2em}
\usepackage[hidelinks]{hyperref}
\usepackage{aliascnt}
\usepackage[capitalise,nameinlink]{cleveref}
\newcommand{\sharedthm}[2]{%
	\newaliascnt{#1}{thm}%
	\newtheorem{#1}[#1]{#2}%
	\aliascntresetthe{#1}%
}
\newtheorem{thm}{Theorem}
\sharedthm{lem}{Lemma}
\sharedthm{prop}{Proposition}
\sharedthm{cor}{Corollary}
\theoremstyle{definition}
\sharedthm{defi}{Definition}

\theoremstyle{remark}
\sharedthm{rem}{Remark}
\crefname{thm}{Theorem}{Theorems}
\crefname{lem}{Lemma}{Lemmas}
\crefname{prop}{Proposition}{Propositions}
\crefname{cor}{Corollary}{Corollaries}
\crefname{defi}{Definition}{Definitions}
\crefname{rem}{Remark}{Remarks}
\newcommand{\N}{\mathbb{N}}
\newcommand{\Z}{\mathbb{Z}}
\newcommand{\R}{\mathbb{R}}
\newcommand{\C}{\mathbb{C}}
\newcommand{\T}{\mathbb{T}}
\newcommand{\diffd}{\mathrm{d}}
\newcommand{\Id}{\mathrm{Id}}

\DeclarePairedDelimiter{\norm}{\lVert}{\rVert}
\DeclarePairedDelimiter{\abs}{\lvert}{\rvert}

\newcommand{\bH}{\mathbf{H}}
\newcommand{\bB}{\mathbf{B}}
\newcommand{\Hr}{\bH^r_\infty}
\newcommand{\bs}{\mathbf{s}}
\newcommand{\bk}{\mathbf{k}}
\newcommand{\bl}{\mathbf{l}}
\newcommand{\bj}{\mathbf{j}}
\newcommand{\bx}{\mathbf{x}}
\newcommand{\bh}{\mathbf{h}}

\newcommand{\bt}{\mathbf{t}}
\newcommand{\bu}{\mathbf{u}}
\newcommand{\bv}{\mathbf{v}}
\newcommand{\by}{\mathbf{y}}

\newcommand{\bz}{\mathbf{z}}

\newcommand{\bell}{\boldsymbol{\ell}}
\newcommand{\bzero}{\mathbf{0}}
\newcommand{\glin}{g^{\mathrm{lin}}}

\newcommand{\mA}{\mathbf{A}}
\newcommand{\mM}{\mathbf{M}}
\newcommand{\mI}{\mathbf{I}}

\title{Smolyak is sharp in the uniform norm: Gelfand widths and best hyperbolic cross approximation of mixed H\"older--Zygmund spaces}
\author[a,b]{Bernd Käßemodel%
	\thanks{bernd.kaessemodel@math.tu-chemnitz.de}\textsuperscript{,}}
\author[c,d]{Kateryna Pozharska%
	\thanks{pozharska@ins.uni-bonn.de}\textsuperscript{,}}
\author[a]{Tino Ullrich%
	\thanks{tino.ullrich@math.tu-chemnitz.de}\textsuperscript{,}}
\affil[a]{Chemnitz University of Technology, Faculty of Mathematics}
\affil[b]{Leipzig University, Faculty of Mathematics and Computer Science}
\affil[c]{University of Bonn, Institute for Numerical Simulation}
\affil[d]{Institute of Mathematics of NAS of Ukraine}
\date{\today}

\begin{document}
	\maketitle

\begin{abstract}
We show that Smolyak's algorithm on sparse grids is optimal for the recovery of functions with bounded mixed differences in the uniform norm.
For the mixed H\"older--Zygmund space $\Hr$ on $\T^d$, its error $m^{-r}(\log m)^{(d-1)(r+1)}$ with $m$ nodes is the order of the linear widths and even of the Gelfand widths, so no reconstruction from $m$ prescribed continuous linear measurements improves the worst-case order, even if the reconstruction is nonlinear.
Smolyak's algorithm is also as good as best uniform approximation from the hyperbolic cross, whose error we show to be of the same order.
Both lower bounds were open for $d\ge3$.
In contrast, for $d\ge3$ and $r>1/2$ the optimal subspaces for the Kolmogorov widths are better by the factor $(\log m)^{(d-2)/2}$.
For the Gelfand widths, we construct a trigonometric polynomial in the common kernel (null space) of the measurements whose small dyadic blocks add up coherently.
For best approximation, we test an explicitly constructed function against the error functional of a tailored windowed Frolov cubature rule.
\end{abstract}



	\section{Introduction}\label{sec:intro}

Sparse grids, going back to Smolyak \cite{s1963}, are the classical deterministic tool for the approximation of multivariate functions with dominating mixed smoothness, see \cite{bg2004,dtu2018,t1993a}.
Smolyak's algorithm recovers a function from its values on a sparse grid, and it does so by a linear method.
In this paper, we show that for the periodic mixed H\"older--Zygmund space $\Hr=\bB^r_{\infty,\infty}$ on $\T^d=(\R/\Z)^d$, $r>0$, of functions with bounded mixed differences, see Section~\ref{sec:prelim}, Smolyak's algorithm with $m$ function values on a sparse grid is optimal in order in the uniform norm. No reconstruction from $m$ prescribed continuous linear measurements improves its worst-case order, even if the reconstruction is nonlinear.
This is surprising in view of recent findings that, for $d\ge2$ and $1<p<\infty$, sparse grids are not optimal in $L_p$, see \cite{du2015}, while sparse grids corrected by digital nets are optimal for $r>\max\{1/p,1/2\}$, see \cite{knu2026a} and Section~\ref{sec:remarks}.
We also show that the error of Smolyak's algorithm cannot be improved by best uniform approximation from the trigonometric polynomials on the step hyperbolic cross, even though the approximant may then depend nonlinearly on the function.
Altogether, we give the sharp orders of all the mentioned quantities in every dimension in Theorems~\ref{thm:main} and~\ref{thm:hc} below.

In fact, on the unit ball of $\Hr$, whose elements are continuous, we compare the minimal worst-case errors in $L_\infty$ of algorithms that use $m$ arbitrary linear measurements ($c_m$), of linear algorithms of rank $m$ ($\lambda_m$), and of nonlinear and linear algorithms that use $m$ function values ($g_m$ and $\glin_m$), see below for the precise definitions.

\begin{thm}\label{thm:main}
  Let $d\in\N$ and $r>0$. For $m\ge2$,
  \[
    c_m(\Hr)_\infty\ \asymp\ \lambda_m(\Hr)_\infty\ \asymp\ g_m(\Hr)_\infty\ \asymp\ \glin_m(\Hr)_\infty
    \ \asymp\ m^{-r}(\log m)^{(d-1)(r+1)} .
  \]
\end{thm}

The upper bound is attained by Smolyak's algorithm with $m$ function values on a sparse grid, see \eqref{eq:upper} below.
Hence the full logarithmic factor of Smolyak's algorithm is necessary in $L_\infty$, even for nonlinear reconstruction from arbitrary linear information.
On the other hand, for $d\ge3$ and $r>1/2$ the Kolmogorov widths are smaller by the factor $(\log m)^{(d-2)/2}$, see \eqref{eq:kolm} below, so other $m$-dimensional subspaces approximate even better than the hyperbolic cross.
The lower bound for $\lambda_m(\Hr)_\infty$ was known for $d=2$ from the Kolmogorov widths \cite[Thm.~4.3.14]{dtu2018}.
For $d\ge3$ the order of $\lambda_m(\Hr)_\infty$ and of the corresponding linear sampling numbers was unknown \cite[p.~67 and Rem.~5.4.3]{dtu2018}.
This case, $p=q=\infty$ for $d\ge3$, belongs to the missing cases of Open Problem~4.8 on $\lambda_m(\bH^r_p)_q$ and of Open Problem~5.3 on the linear sampling numbers of $\bH^r_p$ in $L_q$, see \cite[pp.~70 and 93]{dtu2018}.
Theorem~\ref{thm:main} settles it.
It is known that $\lambda_m(\Hr)_{\bB^0_{\infty,1}}\asymp m^{-r}(\log m)^{(d-1)(r+1)}$, see \cite[Cor.~1]{rr2019} and also \cite[Thm.~4.2]{pr2025}.
Here the index indicates that the error is measured in the space $\bB^0_{\infty,1}$ (denoted by $B_{\infty,1}$ in \cite{rr2019,pr2025}), and similarly for $d_m$ and $E_{Q_n}$.
Its norm $\norm f_{\bB^0_{\infty,1}}=\sum_{\bs}\norm{\delta^\varphi_{\bs}f}_\infty$, with the smooth blocks of Section~\ref{sec:prelim}, is stronger than $\norm f_\infty$.
For $d\ge3$, Theorem~\ref{thm:main} shows that this order does not improve in $L_\infty$, as conjectured by Pozharska and Romanyuk \cite[Conj.~2]{pr2025}.
For $\bH^r_p$ in $L_q$ with $r>1/p$, earlier optimality results for sparse grids cover $1<p<q\le2$, see \cite{d1991}, and $2<p<q<\infty$, see \cite[Thm.~8.3 and Cor.~8.4(ii)]{bu2017} and also \cite{d2018}.

\paragraph{Smolyak's algorithm.}
The upper bound in Theorem~\ref{thm:main} comes from an easy calculation, which shows that the error of Smolyak's algorithm in the uniform norm is of order $2^{-rn}n^{d-1}$ at level $n$.
Smolyak's algorithm is built from univariate bounded linear operators $U_j$ on $C(\T)$, $j\in\N_0$, such that
\begin{equation}\label{eq:univariate}
  \norm{I-U_j}_{\bH^r_\infty(\T)\to C(\T)}\lesssim2^{-rj}.
\end{equation}
Put $U_{-1}\coloneqq0$ and $\mathcal R_j\coloneqq U_j-U_{j-1}$, so that the univariate identity on $\bH^r_\infty(\T)$ is the telescoping sum $I=\sum_{j\ge0}\mathcal R_j$.
Taking tensor products and keeping only the terms with $\abs{\bj}_1\le n$ gives the Smolyak operator of level $n$,
\[
  T_n\coloneqq\sum_{\bj\in\N_0^d,\ \abs{\bj}_1\le n}\mathcal R_{j_1}\otimes\cdots\otimes\mathcal R_{j_d},
\]
see \cite{su2007,ww1995} for this point of view.
If the $U_j$ are sampling operators with $\lesssim2^j$ nodes, then by the combination formula $T_nf$ uses only the values of $f$ on a sparse grid with $m_n\lesssim2^nn^{d-1}$ points, see \cite[Ch.~5]{dtu2018}.
The following ``crude'' error bound is the standard argument in the analysis of sparse grids, see \cite{s1963}, \cite[Lem.~2]{ww1995} for tensor product problems, \cite[Rem.~9]{bnr2000}, \cite{t1993b} and \cite[(3.64) and Thm.~3.8]{bg2004}.
For $f\in\Hr$ the error is the sum of the omitted terms, and the triangle inequality bounds it by the sum of their norms,
\begin{equation}\label{eq:error-formula}
  \norm{f-T_nf}_\infty
  \le\sum_{\abs{\bj}_1>n}\bigl\|(\mathcal R_{j_1}\otimes\cdots\otimes\mathcal R_{j_d})f\bigr\|_\infty
  \lesssim\sum_{k>n}k^{d-1}2^{-rk}\norm f_{\Hr}
  \asymp2^{-rn}n^{d-1}\norm f_{\Hr}.
\end{equation}
This uses only that there are $\asymp k^{d-1}$ indices with $\abs{\bj}_1=k$, and the bound
\begin{equation}\label{eq:single-term}
  \norm{\mathcal R_{j_1}\otimes\cdots\otimes\mathcal R_{j_d}}_{\Hr\to C(\T^d)}
  \lesssim2^{-r\abs{\bj}_1}
\end{equation}
for each single term.
For the de la Vall\'ee Poussin sampling operators below, this is part of the sampling characterization of $\Hr$ by Byrenheid and T.~Ullrich \cite[Thm.~5.9]{bu2017}, see also \cite{su2009} for the tensor product structure.

\begin{figure}[!t]
\centering
\includegraphics{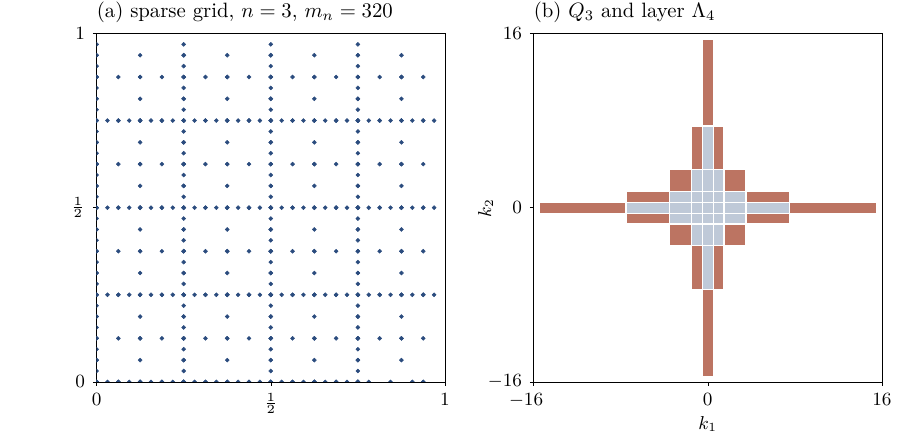}
\caption{Sparse grid and hyperbolic cross for $d=2$. (a) The nodes used by $T_3$ are the union of the equispaced tensor grids of size $2^{j_1+2}\times2^{j_2+2}$ over $j_1+j_2=3$. (b) $Q_3$ and the layer $\Lambda_4=Q_4\setminus Q_3$. The lower bound in Section~\ref{sec:lower} uses only the layer.}
\label{fig:sparse-grid}
\end{figure}

From now on, $U_j$ is the de la Vall\'ee Poussin sampling operator on the $2^{j+2}$ equispaced nodes $X_j=2^{-j-2}\{0,\ldots,2^{j+2}-1\}$, denoted by $R_{2^j}$ in \cite[p.~73]{dtu2018}.
It satisfies \eqref{eq:univariate} by Jackson's inequality, since it is uniformly bounded on $C(\T)$ and reproduces trigonometric polynomials of degree at most $2^j$.
Since these sets are nested, $T_n$ uses $m_n\asymp 2^nn^{d-1}$ points on the union of the tensor grids with $\abs{\bj}_1=n$ (Figure~\ref{fig:sparse-grid}), see \cite{bg2004,su2007}.
For $n\ge1$ and $r>0$,
\begin{equation}\label{eq:upper}
  \sup_{\norm f_{\Hr}\le1}\norm{f-T_nf}_\infty
  \asymp 2^{-rn}n^{d-1}
  \asymp m_n^{-r}(\log m_n)^{(d-1)(r+1)} .
\end{equation}
The upper bound is \eqref{eq:error-formula}, which goes back to Temlyakov \cite{t1985}.
The lower bound for $T_n$ is due to Sickel and T.~Ullrich \cite{su2007}, see also \cite[Thm.~3 and Cor.~4]{su2006}, \cite[Prop.~2.5 and Rem.~2.17]{u2007diss}, and it also follows from Theorem~\ref{thm:main}.
For Sobolev spaces of dominating mixed smoothness we refer to \cite{u2008}.
Since $n\asymp\log m_n$, the factor $(\log m_n)^{r(d-1)}$ comes from the size of the sparse grid and the factor $(\log m_n)^{d-1}$ from the triangle inequality.

Theorem~\ref{thm:main} shows that the ``crude'' estimate \eqref{eq:error-formula} is optimal, not only for Smolyak's algorithm, but among all methods based on $m$ linear measurements.
In particular, every Smolyak operator built from sampling operators with $\lesssim2^j$ nodes and \eqref{eq:single-term} is optimal.
This is special to the uniform norm.
It was first observed by Temlyakov \cite{t1993b} for the Sobolev spaces $\mathbf W^r_2$ with $r>1/2$, where $c_m$, $\lambda_m$ and $\glin_m$ have the order $m^{-(r-1/2)}(\log m)^{(d-1)r}$ in every dimension, see \cite[Thm.~5.4.1(iii)]{dtu2018}.
For $\bH^r_p$ in $L_p$ with $d \ge 2$, $1<p<\infty$ and $r>\max\{1/p,1/2\}$, linear algorithms on the sparse grid lose the factor $(\log m)^{(d-1)\min\{1-1/p,1/2\}}$, whereas sparse grids corrected by digital nets attain the optimal rate \cite{knu2026a}, see Section~\ref{sec:remarks}.

\paragraph{Widths and optimal sampling recovery.}
For a Banach space $F\hookrightarrow C(\T^d)$ the Kolmogorov and linear widths in $L_\infty$ are
\begin{align*}
 d_m(F)_\infty&=\inf_{\substack{U\subset L_\infty\\ \dim U\le m}}\ \sup_{\norm f_F\le1}\ \inf_{u\in U}\norm{f-u}_\infty,\\
 \lambda_m(F)_\infty&=\inf_{\substack{A\colon F\to L_\infty\ \text{bounded linear}\\ \operatorname{rank}A\le m}}\ \sup_{\norm f_F\le1}\norm{f-Af}_\infty .
\end{align*}
Allowing arbitrary reconstruction from $m$ continuous linear measurements chosen in advance gives
\[
 c_m(F)_\infty=\inf_{\ell_1,\dots,\ell_m\in F'}\ \inf_{\psi\colon\C^m\to L_\infty}
 \sup_{\norm f_F\le1}\norm[\big]{f-\psi(\ell_1(f),\dots,\ell_m(f))}_\infty .
\]
We call these Gelfand widths, in the sense of information-based complexity \cite{kpuu2026,nu2026}.
Restricting $\psi$ to linear maps gives $\lambda_m$.
Restricting the measurements to point evaluations gives the sampling numbers $g_m(F)_\infty$ for arbitrary $\psi$ and $\glin_m(F)_\infty$ for linear $\psi$.
These quantities satisfy
\[
  d_m\le\lambda_m\le\glin_m,\qquad
  c_m\le\lambda_m,\qquad c_m\le g_m\le\glin_m .
\]
Since $L_\infty$ has the extension property, in fact $c_m(F)_\infty=\lambda_m(F)_\infty$, see \cite[Sect.~4.2.2]{nw2008}.

\paragraph{A new lower bound. }
For the lower bound in Theorem~\ref{thm:main} it suffices to consider a single hyperbolic layer, that is, the space $V_n$ of trigonometric polynomials with frequencies in the $S_n\asymp n^{d-1}$ dyadic blocks $\delta_{\bs}$ with $\abs{\bs}_1=n$, see Figure~\ref{fig:sparse-grid}.
Each of these blocks has $2^n$ frequencies and carries the weight $2^{rn}$ in the norm of $\bH^{r,\delta}_\infty$, which dominates the norm of $\Hr$ by Lemma~\ref{lem:dirichlet}.
Proposition~\ref{prop:layer} shows that every subspace $L\subset V_n$ of at least half the dimension, for instance the common kernel (null space) of $m$ measurements with $2m\le\dim V_n=2^nS_n$, contains a polynomial $g$ with
\[
  \max_{\abs{\bu}_1=n}\norm{\delta_{\bu}g}_\infty\lesssim 2^n,
  \qquad
  \norm g_\infty\gtrsim 2^nS_n ,
\]
the sizes of the Dirichlet kernel of the layer.
Hence the blocks of $g$ add up coherently,
\begin{equation}\label{eq:coherent}
  \Bigl\|\sum_{\abs{\bs}_1=n}\delta_{\bs}g\Bigr\|_\infty\ \gtrsim\ \sum_{\abs{\bs}_1=n}\norm{\delta_{\bs}g}_\infty ,
\end{equation}
and, suitably normalized, $g$ lies in the unit ball of $\Hr$, all its measurements vanish, and its uniform norm is of the order $2^{-rn}n^{d-1}$ of the error in \eqref{eq:error-formula}.
To construct $g$, we start from the reproducing kernel of $L$, which is large on the diagonal, and modify it so that none of its blocks becomes too large.

\paragraph{Best approximation from the step hyperbolic cross.}
Our second result concerns best uniform approximation from $\mathcal T(Q_n)$, the space of trigonometric polynomials with frequencies in the step hyperbolic cross $Q_n$ (Section~\ref{sec:prelim} and Figure~\ref{fig:sparse-grid}).
For $f\in C(\T^d)$ and a space $F\hookrightarrow C(\T^d)$ we write
\[
  E_{Q_n}(f)_\infty\coloneqq\inf_{t\in\mathcal T(Q_n)}\norm{f-t}_\infty,\qquad
  E_{Q_n}(F)_\infty\coloneqq\sup_{\norm f_F\le1}E_{Q_n}(f)_\infty .
\]
Here the approximant may depend nonlinearly on $f$, so Theorem~\ref{thm:main} does not give a lower bound for $E_{Q_n}$.
Truncation gives $E_{Q_n}(\Hr)_\infty\lesssim 2^{-rn}n^{d-1}$, see \cite[p.~73]{dtu2018}, where the factor $n^{d-1}$ reflects the number of blocks on the first omitted layer.
In $\bB^0_{\infty,1}$, $E_{Q_n}(\Hr)_{\bB^0_{\infty,1}}\asymp2^{-rn}n^{d-1}$ is known \cite[Thm.~4]{rr2019} (see also \cite[Thm.~3.5]{pr2025}).
Temlyakov proved the matching lower bound for the $L_\infty$-error in dimension two by a Riesz product \cite{t1980}.
For $d\ge3$ the lower bound in $L_\infty$ remained open \cite[p.~70, Open Problem~4.7]{dtu2018}.
It is also a special case of the conjecture of Pozharska and Romanyuk \cite[Rem.~3.7 and Conj.~1]{pr2025}, with equal smoothness in all variables.
We prove this lower bound.

\begin{thm}\label{thm:hc}
Let $d\in\N$ and $r>0$. For $n\ge1$,
\begin{equation}\label{eq:rate}
  E_{Q_n}(\Hr)_\infty
  \asymp 2^{-rn}n^{d-1} .
\end{equation}
Moreover, there is a single real function $f$ in the unit ball of $\Hr$ such that
\[
  E_{Q_n}(f)_\infty\asymp 2^{-rn}n^{d-1},\qquad n\ge1.
\]
\end{thm}
Best approximation is not based on finitely many linear measurements, and so Theorem~\ref{thm:main} does not help.
The lower bound needs a new idea and rests on duality with cubature rules.
We use a suitably tailored windowed Frolov rule $\mathrm F_n$, see \cite{f1976,uu2016} with nodes on a whole lattice, so $n$ does not refer to the number of nodes but to the scaling of the underlying lattice.
Its weights are nonnegative and sum to one, and it is exact on $\mathcal T(Q_n)$, hence
\[
  \abs[\Big]{\mathrm F_n(f)-\int_{\T^d}f}\le2E_{Q_n}(f)_\infty .
\]
Moreover, near each of the $\asymp n^{d-1}$ rectangles at level $n$ we pick a single frequency just outside the cross, where the error of $\mathrm F_n$ is positive and of order one.
For the sum of the corresponding cosines the errors therefore add up without cancellation.

\paragraph{Smolyak is optimal in two ways.}
First, by Theorem~\ref{thm:main}, Smolyak's algorithm with $m$ function values on a sparse grid is as good as any algorithm, linear or not, that uses $m$ arbitrary linear measurements, since $c_m(\Hr)_\infty\asymp\glin_m(\Hr)_\infty$.
Second, by Theorem~\ref{thm:hc}, it is as good as best approximation from the hyperbolic cross.
Indeed, the rate in \eqref{eq:rate} in terms of the dimension $m=\#Q_n\asymp 2^nn^{d-1}$ is $m^{-r}(\log m)^{(d-1)(r+1)}$, the same as in Theorem~\ref{thm:main}.
The de la Vall\'ee Poussin operator $U_j$ has frequencies $\abs k<2^{j+1}$, so that $T_nf\in\mathcal T(Q_{n+d})$ and $\dim\mathcal T(Q_{n+d})\asymp m_n$, see \cite[p.~73]{dtu2018}.
By \eqref{eq:upper} and Theorem~\ref{thm:hc},
\[
  \sup_{\norm f_{\Hr}\le1}\norm{f-T_nf}_\infty\ \asymp\ E_{Q_{n+d}}(\Hr)_\infty\ \asymp\ E_{Q_n}(\Hr)_\infty .
\]
On the unit ball, Smolyak's algorithm is therefore as good as best approximation from its own range, although it is linear, explicit and uses only function values on a sparse grid.

\paragraph{Kolmogorov widths.}
Best approximation from the hyperbolic cross is one admissible choice of subspace in the Kolmogorov widths, but not the optimal one.
For $d\ge3$ and $r>1/2$, Bilyk, Neumayer and T.~Ullrich \cite[Thm.~1.3(ii)]{bnu2026} proved the lower bound matching the upper bound of Belinskii \cite{b1990}, settling \cite[Conj.~4.3.15]{dtu2018}, that is,
\begin{equation}\label{eq:kolm}
  d_m(\Hr)_\infty\ \asymp\ m^{-r}(\log m)^{(d-1)(r+1/2)+1/2}.
\end{equation}
For $d\ge3$ this is smaller than the rate in Theorems~\ref{thm:main} and~\ref{thm:hc} by the factor $(\log m)^{(d-2)/2}$.
Hence optimal subspaces are not hyperbolic crosses, and by Theorem~\ref{thm:main} no method can exploit them using only $m$ linear measurements of $f$.
Moreover, no explicit optimal subspace is known, since the upper bound rests on random subspaces via Kashin's theorem on the widths of finite-dimensional balls \cite{k1977,gg1984}, see \cite[Sect.~4.3]{dtu2018} and \cite{v2008}.
In $\bB^0_{\infty,1}$, in contrast, also $d_m(\Hr)_{\bB^0_{\infty,1}}$ and the entropy numbers are of order $m^{-r}(\log m)^{(d-1)(r+1)}$, see \cite[Thm.~5]{rr2019} and \cite[Thm.~4.2]{pr2025}.
So of $\lambda_m$, $E_{Q_n}$ and $d_m$, only $d_m$ becomes smaller in $L_\infty$ for $d\ge3$.

\paragraph{Outline.}
Section~\ref{sec:prelim} recalls the function spaces and the dyadic decompositions.
Section~\ref{sec:lower} proves Proposition~\ref{prop:layer} on a single hyperbolic layer and the lower bound in Theorem~\ref{thm:main}.
Section~\ref{sec:hc} proves Theorem~\ref{thm:hc}, using the facts on lattices and quotient tori collected in \ref{app:harmonic}.
Section~\ref{sec:remarks} compares our results with other widths and sampling results, and Section~\ref{sec:num} compares Smolyak's algorithm numerically with least squares on the hyperbolic cross.

\paragraph{Notation.}
Let $\N_0=\N\cup\{0\}$ and $\T=\R/\Z$.
We use normalized Lebesgue measure on $\T^d$ and write $e_{\bk}(\bx)=e^{2\pi i\bk\cdot\bx}$ for $\bk\in\Z^d$ (also for $d=1$), $\langle f,g\rangle=\int_{\T^d} f\bar g$, $\hat f(\bk)=\langle f,e_{\bk}\rangle$ and $\abs{\bs}_1=\sum_i\abs{s_i}$ for $\bs\in\Z^d$.
$\norm{\cdot}_p$ is the norm of $L_p(\T^d)$, $1\le p\le\infty$, and $C(\T^d)$ carries the uniform norm.
For a finite set $Q$, $\#Q$ denotes its cardinality, and for a measurable set $K\subset\R^d$, $\abs K$ denotes its Lebesgue measure.
For nonnegative $a,b$ we write $a\lesssim b$ if $a\le Cb$ with a constant $C>0$, and $a\asymp b$ if $a\lesssim b\lesssim a$.
The constants in $\lesssim$ and $\asymp$ may depend on $d$, $r$ and the choice of equivalent norms.
A subscript indicates restricted dependence.

	\section{Function spaces and dyadic decompositions}\label{sec:prelim}

We follow \cite[Sect.~2.3]{dtu2018}.
For $\bs\in\N_0^d$ let
\begin{align*}
\rho(\bs)&\coloneqq\bigl\{\bk\in\Z^d:\ \lfloor2^{s_i-1}\rfloor\le\abs{k_i}<2^{s_i},\ i=1,\dots,d\bigr\},\\
R_{\bs}&\coloneqq\bigl\{\bk\in\Z^d:\ \abs{k_i}<2^{s_i},\ i=1,\dots,d\bigr\}=\bigcup_{\bt\le\bs}\rho(\bt),
\end{align*}
where $\bt\le\bs$ is meant componentwise, and for $n\in\N_0$ let $Q_n\coloneqq\bigcup_{\abs{\bs}_1\le n}\rho(\bs)=\bigcup_{\abs{\bs}_1\le n}R_{\bs}$ be the step hyperbolic cross, see Figure~\ref{fig:sparse-grid}.
For a finite set $Q\subset\Z^d$, $\mathcal T(Q)$ denotes the trigonometric polynomials with frequencies in $Q$.
For $f\in L_1(\T^d)$ and $\bs\in\N_0^d$ let
\[
\delta_{\bs}f\coloneqq\sum_{\bk\in\rho(\bs)}\hat f(\bk)\,e_{\bk}
\]
be the dyadic (Dirichlet) block of $f$.

Let $r>0$ and fix an integer $l>r$.
For $\bh\in\R^d$ and $e\subset\{1,\dots,d\}$ let $\Delta^{l,e}_{\bh}\coloneqq\prod_{i\in e}\Delta^l_{h_i,i}$ be the mixed difference operator, where $\Delta^l_{h_i,i}$ is the $l$-th difference with step $h_i$ in the $i$-th variable, and $\Delta^{l,\emptyset}_{\bh}=\Id$.
Following \cite[Def.~3.2.1]{dtu2018}, the space $\Hr$ consists of all $f\in C(\T^d)$ with
\[
\norm f_{\Hr}^{\Delta}\coloneqq\sum_{e\subset\{1,\dots,d\}}\ \sup_{0<\abs{h_i}\le1,\ i\in e}\Bigl(\prod_{i\in e}\abs{h_i}^{-r}\Bigr)\norm{\Delta^{l,e}_{\bh}f}_\infty<\infty .
\]
It coincides with $\bB^r_{\infty,\infty}$ and does not depend on $l$, up to equivalent norms \cite[Def.~3.2.3]{dtu2018}.

Fix once and for all a smooth frequency window $\varphi_0\in C_0^\infty(\R)$ equal to one on $[-1/2,1/2]$ and supported in $[-1,1]$.
For $j\ge1$ put $\varphi_j(\xi)=\varphi_0(2^{-j}\xi)-\varphi_0(2^{1-j}\xi)$.
Then $\sum_{j\ge0}\varphi_j=1$ and $\varphi_j$ for $j\ge1$ vanishes outside $2^{j-2}<\abs{\xi}<2^j$.
This choice of scale gives
\[
  \delta^\varphi_{\bs}f\coloneqq\sum_{\bk\in\Z^d}\Bigl(\prod_{i=1}^d\varphi_{s_i}(k_i)\Bigr)\hat f(\bk)\,e_{\bk}\ \in\ \mathcal T(R_{\bs}).
\]
From now on we use the equivalent norm \cite[Lem.~3.3.4]{dtu2018}
\[
  \norm f_{\Hr}\coloneqq\sup_{\bs\in\N_0^d}2^{r\abs{\bs}_1}\norm{\delta^\varphi_{\bs}f}_\infty .
\]
For every $f\in\Hr$ the series $f=\sum_{\bs}\delta^\varphi_{\bs}f$ converges absolutely in $C(\T^d)$ since $\sum_{\bs}2^{-r\abs{\bs}_1}<\infty$.
By the supports of the $\varphi_j$,
\begin{equation}\label{eq:overlap}
  \delta^\varphi_{\bt}\delta_{\bs}\ne0
  \quad\Longrightarrow\quad s_i\le t_i\le s_i+1,\quad i=1,\ldots,d.
\end{equation}

Replacing the smooth blocks $\delta^\varphi_{\bs}$ by the Dirichlet blocks $\delta_{\bs}$ gives the quantity
\[
\norm f_{\bH^{r,\delta}_\infty}\coloneqq\sup_{\bs\in\N_0^d}2^{r\abs{\bs}_1}\norm{\delta_{\bs}f}_\infty ,
\]
and we denote by $\bH^{r,\delta}_\infty$ the space of all $f\in C(\T^d)$ for which it is finite.

\begin{lem}\label{lem:dirichlet}
For $f\in\bH^{r,\delta}_\infty$ we have $\norm f_{\Hr}\lesssim\norm f_{\bH^{r,\delta}_\infty}$.
\end{lem}
\begin{proof}
The series $\sum_{\bs}\delta_{\bs}f$ converges uniformly, and its limit has the same Fourier coefficients as $f$, hence equals $f$.
By \eqref{eq:overlap}, $\delta^\varphi_{\bt}f=\sum_{\bs}\delta^\varphi_{\bt}\delta_{\bs}f$ has at most $2^d$ nonzero terms.
Since the $\delta^\varphi_{\bt}$ are uniformly bounded on $C(\T^d)$ we get the result.
\end{proof}
	\section{Linear widths and hyperbolic layers}\label{sec:lower}

For $n\in\N_0$ let
\[
  \mathcal S_n:=\{\bs\in\N_0^d:\abs{\bs}_1=n\},\qquad
  S_n:=\#\mathcal S_n=\binom{n+d-1}{d-1}.
\]
With $Q_{-1}=\emptyset$ we have
\[
  \Lambda_n:=\bigcup_{\bs\in\mathcal S_n}\rho(\bs)=Q_n\setminus Q_{n-1},
  \qquad V_n:=\mathcal T(\Lambda_n),\qquad \dim V_n=2^nS_n .
\]
The layer is shown in Figure~\ref{fig:sparse-grid} for $d=2$. Here we used $\#\rho(\bs)=2^{\abs{\bs}_1}$, and on $V_n$ the blocks $\delta_{\bs}$, $\bs\in\mathcal S_n$, are mutually orthogonal projections.

For a finite set $Q\subset\Z^d$ let $D_Q:=\sum_{\bk\in Q}e_{\bk}$ be its Dirichlet kernel \cite[Sect.~2.3]{dtu2018}.
For $\bs\in\N_0^d$ we write $D_{\bs}:=D_{\rho(\bs)}$.
These block kernels are real and even by symmetry.
We have $\norm{D_{\bs}}_2^2=2^n$ for $\bs\in\mathcal S_n$ and $\norm{D_{\Lambda_n}}_2^2=2^nS_n$, and for $v\in V_n$, $\bs\in\mathcal S_n$ and $\bx\in\T^d$,
\[
  (\delta_{\bs}v)(\bx)=\bigl\langle v,D_{\bs}(\cdot-\bx)\bigr\rangle,\qquad
  v(\bx)=\bigl\langle v,D_{\Lambda_n}(\cdot-\bx)\bigr\rangle.
\]
Thus $(\by,\bx)\mapsto D_{\Lambda_n}(\by-\bx)$ is the reproducing kernel of $V_n$ with respect to the inner product of $L_2$.
We use the sharp frequency windows $\delta_{\bs}$ here because the block projections must be mutually orthogonal.

\begin{lem}\label{lem:products}
For $\bs,\bt\in \mathcal S_n$, $v_{\bs}\in \mathcal T(\rho(\bs))$ and $v_{\bt}\in \mathcal T(\rho(\bt))$,
\[
\norm{v_{\bs}v_{\bt}}_2^2\ \le\ 2^{n-\abs{\bs-\bt}_1/2}\,\norm{v_{\bs}}_2^2\norm{v_{\bt}}_2^2 .
\]
\end{lem}
\begin{proof}
For $\bk\in\Z^d$, $\widehat{v_{\bs}v_{\bt}}(\bk)=\sum_{\bl}\hat v_{\bs}(\bl)\hat v_{\bt}(\bk-\bl)$. In coordinate $i$, a term can be nonzero for at most $\min\{2^{s_i},2^{t_i}\}$ values of $l_i$, so at most $2^{\sum_i\min\{s_i,t_i\}}=2^{n-\abs{\bs-\bt}_1/2}$ terms are nonzero, using $\abs{\bs}_1=\abs{\bt}_1=n$. By Cauchy--Schwarz,
\[
\abs{\widehat{v_{\bs}v_{\bt}}(\bk)}^2\le2^{n-\abs{\bs-\bt}_1/2}\sum_{\bl\in\Z^d}\abs{\hat v_{\bs}(\bl)}^2\abs{\hat v_{\bt}(\bk-\bl)}^2 .
\]
Summing over $\bk$, interchanging the summations and using Parseval's identity twice, we obtain
\begin{align*}
\norm{v_{\bs}v_{\bt}}_2^2
=\sum_{\bk\in\Z^d}\abs{\widehat{v_{\bs}v_{\bt}}(\bk)}^2
&\le2^{n-\abs{\bs-\bt}_1/2}\sum_{\bl\in\Z^d}\abs{\hat v_{\bs}(\bl)}^2\sum_{\bk\in\Z^d}\abs{\hat v_{\bt}(\bk-\bl)}^2\\
&=2^{n-\abs{\bs-\bt}_1/2}\,\norm{v_{\bs}}_2^2\norm{v_{\bt}}_2^2 .
\end{align*}
\end{proof}

\subsection{A large layer sum of bounded blocks}\label{sec:layer}

The following proposition is the heart of the lower bound in Theorem~\ref{thm:main}.
It shows that every subspace of the layer of at least half the dimension contains a polynomial that, up to constants, is as large as the Dirichlet kernel of the layer at some point, while none of its blocks is larger than a Dirichlet block.

\begin{prop}\label{prop:layer}
Let $d\in\N$ and $n\in\N_0$, and let
\[
  V_n=\mathcal T(\Lambda_n)=\Bigl\{\sum_{\bk\in\Lambda_n}c_{\bk}e_{\bk}:\ c_{\bk}\in\C\Bigr\},
  \qquad \Lambda_n=\bigcup_{\bs\in\mathcal S_n}\rho(\bs),
\]
be the space of trigonometric polynomials with frequencies in the hyperbolic layer of level $n$.
For every subspace $L\subset V_n$ there exists a continuous map $\bx\mapsto g_{\bx}$ from $\T^d$ into $L$ such that
\begin{equation}\label{eq:averaged}
  \abs[\Big]{\int_{\T^d}g_{\bx}(\bx)\,\diffd\bx}\ge\tfrac34\dim L,\qquad
  \max_{\bu\in\mathcal S_n}\norm{\delta_{\bu}g_{\bx}}_\infty\le C_1 2^n ,
\end{equation}
where $C_1$ depends only on $d$ and the second bound holds for every $\bx$.
In particular, some $g\in L$ satisfies $\norm g_\infty\ge\tfrac34\dim L$ and $\max_{\bu\in\mathcal S_n}\norm{\delta_{\bu}g}_\infty\le C_1 2^n$.
\end{prop}

For comparison, the Dirichlet kernel $D_{\Lambda_n}(\cdot-\bx)$ of the layer has the value $2^nS_n=\dim V_n$ at $\bx$ and blocks of uniform norm $2^n$.
Thus $g_{\bx}$ behaves like a Dirichlet kernel of the layer centred at $\bx$: on average it keeps a fixed fraction of $\dim L$ on the diagonal, while none of its blocks is larger than a Dirichlet block, up to a constant.

\begin{proof}
\emph{Step 1.}
Let $P_L$ be the $L_2$-orthogonal projection of $V_n$ onto $L$.
Throughout the proof all block indices range over $\mathcal S_n$.
For an orthonormal basis $(v_\nu)$ of $L$ let
\[
  K_L(\bx,\by):=\sum_\nu\overline{v_\nu(\bx)}\,v_\nu(\by)
\]
be the reproducing kernel of $L$, so that $\langle v,K_L(\bx,\cdot)\rangle=v(\bx)$ for $v\in L$.
It is the projection of the Dirichlet kernel of the layer, $K_L(\bx,\cdot)=P_L\bigl(D_{\Lambda_n}(\cdot-\bx)\bigr)$, and its diagonal is the Christoffel function of $L$,
\[
  K_L(\bx,\bx)=\norm{K_L(\bx,\cdot)}_2^2=\sum_\nu\abs{v_\nu(\bx)}^2,
  \qquad
  \int_{\T^d}K_L(\bx,\bx)\,\diffd\bx=\dim L.
\]
Thus $K_L(\bx,\cdot)$ already has the desired average on the diagonal.
However, its individual blocks are only bounded by $2^n\sqrt{S_n}$.
Indeed, by Cauchy--Schwarz,
\[
  \abs{\delta_{\bu}K_L(\bx,\cdot)(\by)}
  =\Bigl|\sum_\nu\overline{v_\nu(\bx)}\,(\delta_{\bu}v_\nu)(\by)\Bigr|
  \le K_L(\bx,\bx)^{1/2}\Bigl(\sum_\nu\abs{(\delta_{\bu}v_\nu)(\by)}^2\Bigr)^{1/2},
\]
where
\[
  K_L(\bx,\bx)\le\#\Lambda_n=2^nS_n,
  \qquad
  \sum_\nu\abs{(\delta_{\bu}v_\nu)(\by)}^2=\norm{P_LD_{\bu}(\cdot-\by)}_2^2\le2^n .
\]
Hence $\abs{\delta_{\bu}K_L(\bx,\cdot)(\by)}\le2^n\sqrt{S_n}$, a factor $\sqrt{S_n}$ more than a Dirichlet block.
The projection $P_L$ mixes the blocks, so all $S_n$ input blocks $D_{\bt}(\cdot-\bx)$ of
\[
  D_{\Lambda_n}(\cdot-\bx)=\sum_{\bt}D_{\bt}(\cdot-\bx)
\]
may contribute to the same output block $\delta_{\bu}K_L(\bx,\cdot)$, and nothing prevents these contributions from adding up.
To control the blocks uniformly, we weight these terms before applying $P_L$.

\emph{Step 2.}
For each input block $\bt$ and output block $\bu$ put
\[
 b_{\bu,\bt}(\bx,\by)
 := \delta_{\bu}P_L\bigl(D_{\bt}(\cdot-\bx)\bigr)(\by)
 =\overline{\delta_{\bt}P_L\bigl(D_{\bu}(\cdot-\by)\bigr)(\bx)} .
\]
The second identity follows from the self-adjointness of $P_L$. It interchanges the roles of the input and output blocks.
For each input block $\bt$ define
\[
  a_{\bt}(\bx):=\max_{\bu,\bs}\max_{\by\in\T^d}
  2^{\abs{\bs-\bt}_1/4}\abs{b_{\bu,\bs}(\bx,\by)b_{\bu,\bt}(\bx,\by)} .
\]
It is large if the contribution of $\bt$ to some output block $\bu$ is large at a point $\by$ where some other input block $\bs$ contributes to $\bu$ as well.
The factor $2^{\abs{\bs-\bt}_1/4}$ makes the sum over $\bt$ converge in Step~3, and Lemma~\ref{lem:products} compensates for it in Step~4.
Since each $b_{\bu,\bs}$ is a trigonometric polynomial in $(\bx,\by)$, each $a_{\bt}$ is continuous.
With $\gamma=2^{-d-2}$ we set
\[
  w_{\bt}(\bx):=\frac{1}{1+\gamma\,2^{-2n}a_{\bt}(\bx)},\qquad
  g_{\bx}:=P_L\sum_{\bt}w_{\bt}(\bx)D_{\bt}(\cdot-\bx)\in L .
\]
The factor $2^{-2n}=\norm{D_{\bu}}_\infty^{-2}$ normalizes $a_{\bt}$.
Since $g_{\bx}(\by)=\sum_{\bu,\bt}w_{\bt}(\bx)\,b_{\bu,\bt}(\bx,\by)$ is jointly continuous, the integral in \eqref{eq:averaged} is well defined.

\emph{Step 3.}
We show that the damping bounds all blocks of $g_{\bx}$.
Fix $\bx,\bu,\by$ and choose $\bs$ maximizing $\abs{b_{\bu,\bs}(\bx,\by)}$.
For every $\bt$,
\[
  \abs{b_{\bu,\bt}(\bx,\by)}^2
  \le\abs{b_{\bu,\bs}(\bx,\by)b_{\bu,\bt}(\bx,\by)}
  \le 2^{-\abs{\bs-\bt}_1/4}a_{\bt}(\bx).
\]
The first inequality holds since $\abs{b_{\bu,\bt}}\le\abs{b_{\bu,\bs}}$, the second by the definition of $a_{\bt}$.
Taking square roots, $\abs{b_{\bu,\bt}(\bx,\by)}\le2^{-\abs{\bs-\bt}_1/8}\sqrt{a_{\bt}(\bx)}$.
The weight compensates the factor $\sqrt{a_{\bt}}$: by the inequality $1+\gamma2^{-2n}a\ge2\sqrt\gamma\,2^{-n}\sqrt a$ between arithmetic and geometric means,
\[
  w_{\bt}(\bx)\sqrt{a_{\bt}(\bx)}
  =\frac{\sqrt{a_{\bt}(\bx)}}{1+\gamma2^{-2n}a_{\bt}(\bx)}
  \le\frac{2^n}{2\sqrt\gamma}=2^{d/2}\,2^n .
\]
Summing over $\bt$, with $\bv=\bs-\bt$, gives
\[
  \abs{(\delta_{\bu}g_{\bx})(\by)}
  \le\sum_{\bt} w_{\bt}(\bx)\abs{b_{\bu,\bt}(\bx,\by)}
  \le 2^{d/2}\,2^n\sum_{\bv\in\Z^d}2^{-\abs{\bv}_1/8}=:C_1(d)\,2^n.
\]

\emph{Step 4.}
It remains to show that the damping costs little on the diagonal.
The damping removes from $K_L(\bx,\cdot)$ the polynomial
\[
  h_{\bx}:=K_L(\bx,\cdot)-g_{\bx}=P_L\sum_{\bt}\bigl(1-w_{\bt}(\bx)\bigr)D_{\bt}(\cdot-\bx)\in L,
  \qquad\text{so}\qquad
  g_{\bx}(\bx)=K_L(\bx,\bx)-h_{\bx}(\bx).
\]
By the reproducing property, $h_{\bx}(\bx)=\langle h_{\bx},K_L(\bx,\cdot)\rangle$, hence $\abs{h_{\bx}(\bx)}\le\norm{h_{\bx}}_2\,K_L(\bx,\bx)^{1/2}$.
Cauchy--Schwarz in $\bx$ and $\int K_L(\bx,\bx)\,\diffd\bx=\dim L$ give
\begin{equation}\label{eq:loss}
  \int_{\T^d}\abs{h_{\bx}(\bx)}\,\diffd\bx
  \le\Bigl(\int_{\T^d}\norm{h_{\bx}}_2^2\,\diffd\bx\Bigr)^{1/2}(\dim L)^{1/2}.
\end{equation}
So it suffices to show that $h_{\bx}$ is small in $L_2$ on average.
Since $P_L$ is a contraction, the $D_{\bt}(\cdot-\bx)$ are mutually orthogonal with $\norm{D_{\bt}}_2^2=2^n$, and $1-w_{\bt}\le\gamma2^{-2n}a_{\bt}$,
\begin{equation}\label{eq:hx}
  \norm{h_{\bx}}_2^2\le2^n\sum_{\bt}\bigl(1-w_{\bt}(\bx)\bigr)^2\le\gamma^22^{-3n}\sum_{\bt}a_{\bt}(\bx)^2 .
\end{equation}
Thus the damping is cheap if the $a_{\bt}$ are small in mean square.
Here Lemma~\ref{lem:products} enters.
Since $\rho(\bt)$ is symmetric, $b_{\bu,\bt}(\cdot,\by)$ has spectrum in $\rho(\bt)$.
For fixed $\bu,\by$ put
\[
 M_{\bu}(\by):=\sum_{\bt}\norm{b_{\bu,\bt}(\cdot,\by)}_2^2
 =\norm{P_L\bigl(D_{\bu}(\cdot-\by)\bigr)}_2^2\le2^n.
\]
Applying Lemma~\ref{lem:products} in $\bx$ gives
\[
 \sum_{\bs,\bt}2^{\abs{\bs-\bt}_1/2}
 \int_{\T^d}\abs{b_{\bu,\bs}(\bx,\by)b_{\bu,\bt}(\bx,\by)}^2\,\diffd\bx
 \le 2^n M_{\bu}(\by)^2\le 2^{2n}M_{\bu}(\by).
\]
We retain the dependence on $\dim L$ by integrating the last factor exactly.
Indeed, Parseval's identity gives
\[
  \sum_{\bu}\int M_{\bu}(\by)\,\diffd\by
  =\sum_{\bu}\sum_{\bk\in\rho(\bu)}\norm{P_Le_{\bk}}_2^2
  =\operatorname{tr}P_L=\dim L .
\]
For fixed $\bx,\bu,\bs,\bt$, the function $\by\mapsto b_{\bu,\bs}(\bx,\by)b_{\bu,\bt}(\bx,\by)$ has frequencies in $\rho(\bu)+\rho(\bu)\subset\{\bk:\abs{k_i}<2^{u_i+1}\}$, hence at most $4^d2^n$ nonzero Fourier coefficients.
Applying Cauchy--Schwarz to its Fourier series gives
\[
  \max_{\by\in\T^d}\abs{b_{\bu,\bs}(\bx,\by)b_{\bu,\bt}(\bx,\by)}^2
  \le4^d2^n\int_{\T^d}\abs{b_{\bu,\bs}(\bx,\by)b_{\bu,\bt}(\bx,\by)}^2\,\diffd\by .
\]
Bounding the maximum over $\bu,\bs$ in the definition of $a_{\bt}$ by a sum after squaring, we obtain
\begin{equation}\label{eq:integrated}
  \int\sum_{\bt}a_{\bt}^2
  \le 4^d2^{3n}\sum_{\bu}\int M_{\bu}
  =4^d2^{3n}\dim L .
\end{equation}
Inserting \eqref{eq:integrated} into \eqref{eq:hx} gives
\[
  \int_{\T^d}\norm{h_{\bx}}_2^2\,\diffd\bx\le\gamma^24^d\dim L=\tfrac1{16}\dim L,
\]
and \eqref{eq:loss} yields $\int\abs{h_{\bx}(\bx)}\,\diffd\bx\le\frac14\dim L$.
Since $g_{\bx}(\bx)=K_L(\bx,\bx)-h_{\bx}(\bx)$, we conclude
\[
  \abs[\Big]{\int_{\T^d}g_{\bx}(\bx)\,\diffd\bx}\ge\dim L-\tfrac14\dim L=\tfrac34\dim L .
\]
This proves \eqref{eq:averaged}.
Choose $\bx_0$ where $\abs{g_{\bx}(\bx)}$ attains its maximum and take $g=g_{\bx_0}$.
Since the kernels $D_{\bt}$ are real, the same argument applies to the real polynomials in $V_n$, of real dimension $2^nS_n$.
\end{proof}

	\subsection{Proof of Theorem~\ref{thm:main}}\label{sec:proof}

The upper bound follows from \eqref{eq:upper}, since $m_n\asymp2^nn^{d-1}$.
For the lower bound we choose $n$ minimal with $2^nS_n\ge2m$.
Since $2S_n/S_{n-1}=2(n+d-1)/n\le2d$, we have $2m\le 2^nS_n<4dm$ and $n\asymp\log m$.
Consequently
\begin{equation}\label{eq:budget}
  2^{-rn}S_n\asymp m^{-r}S_n^{r+1}\asymp m^{-r}(\log m)^{(d-1)(r+1)} .
\end{equation}
For any $m$ continuous linear measurements on $\Hr$, their common kernel (null space) $L$ in $V_n$ has dimension at least $2^nS_n-m\ge 2^{n-1}S_n$.
Proposition~\ref{prop:layer} and Lemma~\ref{lem:dirichlet} give $g\in L$ with
\[
  \norm g_\infty\ge\tfrac38\,2^nS_n,\qquad
  \norm g_{\Hr}\lesssim\norm g_{\bH^{r,\delta}_\infty}
  =2^{rn}\max_{\bu\in\mathcal S_n}\norm{\delta_{\bu}g}_\infty\le C_1 2^{(r+1)n}.
\]
Thus $f=c\,2^{-(r+1)n}g$ lies in the unit balls of both $\Hr$ and $\bH^{r,\delta}_\infty$ for a suitable $c=c(d,r)>0$.

Both $f$ and $-f$ yield zero data, so any reconstruction $\psi$ has worst-case error at least
\[
  \max\{\norm{f-\psi(\bzero)}_\infty,\norm{-f-\psi(\bzero)}_\infty\}
  \ge\norm f_\infty\ge\frac{3c}{8}\,2^{-rn}S_n .
\]
By \eqref{eq:budget} this gives the claimed lower bound for $c_m(\Hr)_\infty$ and hence for all four quantities.

\begin{rem}[Dirichlet blocks]\label{rem:dirichlet}
The proof gives the lower bound already for the smaller space $\bH^{r,\delta}_\infty$, since $f$ lies in its unit ball and only the restriction of the measurements to $V_n$ is used.
Since $\bH^{r,\delta}_\infty\hookrightarrow\Hr$ by Lemma~\ref{lem:dirichlet}, the upper bounds transfer, and Theorem~\ref{thm:main} holds for $\bH^{r,\delta}_\infty$ as well.
Here even the Fourier partial sum on $Q_n$ attains the optimal order, by summing the Dirichlet block bounds over $\abs{\bs}_1>n$.
\end{rem}

	\section{Best approximation from the step hyperbolic cross}\label{sec:hc}

In this section we prove Theorem~\ref{thm:hc}.
The upper bound in \eqref{eq:rate} is well known \cite[p.~73]{dtu2018}.
It follows from Smolyak's algorithm, since $T_{n-d}f\in\mathcal T(Q_n)$ for $n>d$ and \eqref{eq:upper} gives $E_{Q_n}(f)_\infty\le\norm{f-T_{n-d}f}_\infty\lesssim2^{-rn}n^{d-1}\norm f_{\Hr}$, while for $n\le d$ it is trivial.
More directly, since $\sum_{\abs{\bs}_1\le n}\delta^\varphi_{\bs}f\in\mathcal T(Q_n)$ and there are $S_j\asymp j^{d-1}$ indices with $\abs{\bs}_1=j$,
\[
  E_{Q_n}(f)_\infty
  \le \sum_{\abs{\bs}_1>n}\norm{\delta^\varphi_{\bs}f}_\infty
  \le \sum_{j>n}S_j2^{-rj}\norm f_{\Hr}
  \lesssim 2^{-rn}n^{d-1}\norm f_{\Hr}.
\]
It remains to prove the lower bound.
Best approximation allows the approximant to depend on the entire function.
To bound the distance from $\mathcal T(Q_n)$ below, we construct a bounded functional that vanishes on $\mathcal T(Q_n)$.
A cubature rule exact on $Q_n$ supplies such a functional when we subtract the integral.
Let
\[
  \mathrm Q(f)=\sum_jw_jf(\bx_j)
\]
be a cubature rule with countably many nodes $\bx_j\in\R^d$, at which $f\in C(\T^d)$ is evaluated as a $1$-periodic function, and with weights $w_j\ge0$, $\sum_jw_j=1$.
Assume that it is exact on the hyperbolic cross, that is, $\mathrm Q(t)=\int_{\T^d}t$ for $t\in\mathcal T(Q_n)$.
For $t\in\mathcal T(Q_n)$ we have $\mathrm Q(f)-\int f=\mathrm Q(f-t)-\int(f-t)$, and both terms are bounded by $\norm{f-t}_\infty$.
Hence, for $f\in C(\T^d)$,
\begin{equation}\label{eq:duality}
  \abs[\Big]{\mathrm Q(f)-\int_{\T^d}f(\bx)\,\diffd\bx}\le 2E_{Q_n}(f)_\infty .
\end{equation}
For signed weights the factor $2$ becomes $1+\sum_j\abs{w_j}$.
This is the argument of Novak \cite[Prop.~2]{n1986}, who bounds the error of a quadrature rule that is exact on a subspace by the error of best approximation from this subspace, and hence, for a rule exact on a near-optimal subspace, by the Kolmogorov widths.
Sch\"afer and Ullrich \cite[Thm.~4.1]{schu2025} give it for rules with nonnegative weights and treat the positive discretization of general functionals in \cite[Sect.~3]{schu2025}.
We use \eqref{eq:duality} in the other direction, as a lower bound for the best approximation.

\begin{rem}[Richter--Tchakaloff type rules]\label{rem:tchakaloff}
Positive rules that are exact on $\mathcal T(Q_n)$ exist by the Richter--Tchakaloff theorem \cite[Thm.~1.1]{schu2025}, and even with $2\dim\mathcal T(Q_n)$ nodes and weights $w_j\lesssim1/\dim\mathcal T(Q_n)$, see \cite[Thm.~4.2]{nsu2026}.
In our proof, however, the number of nodes plays no role. The rule $\mathrm F_n$ below even uses a whole lattice.
Exactness and positive weights do not make the error on $e_{\bk}$, $\bk\notin Q_n$, nonnegative.
We need it to be nonnegative on every frequency and of order one just outside the cross near each of the $S_n$ rectangles at level $n$.
For a lattice rule the error on $e_{\bk}$ is one if $\bk$ is a nonzero point of the dual lattice and zero otherwise, so it is nonnegative, and what is needed is a dual lattice point just outside the cross near each rectangle.
For $d=2$ the Fibonacci lattice \cite{t1993a} has this property, but for $d\ge3$ no such integer lattice is known.
\end{rem}

\paragraph{Outline of the proof.}
The proof of the lower bound has three parts.
First, for every $n\ge1$ we construct a cubature rule $\mathrm F_n$ that satisfies the assumptions of \eqref{eq:duality}, namely a variant of Frolov's rule with a window that makes it applicable to periodic functions.
Its error vanishes on $\mathcal T(Q_n)$, is nonnegative on every frequency, and is at least $2^{-d}$ at one frequency just outside the cross near each of the $S_n$ rectangles of level $n$ (Proposition~\ref{prop:lattice}).
Second, we superpose cosines with these frequencies, scaled by $2^{-rn}$, over all $\bs\in\mathcal S_n$ and all levels $n$ to a single real function $f$ in $\bH^{r,\delta}_\infty\subset\Hr$.
Third, \eqref{eq:duality} with $\mathrm Q=\mathrm F_n$ bounds $E_{Q_n}(f)_\infty$ from below by the sum of these errors, which is of order $2^{-rn}S_n\asymp2^{-rn}n^{d-1}$.
Since all errors are nonnegative, no cancellation occurs.

\begin{figure}[!t]
\centering
\includegraphics{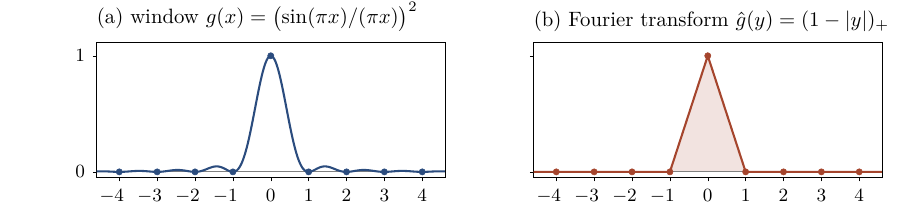}
\caption{Window and tent for $d=1$. Since $\hat g$ vanishes at all nonzero integers, $\int_{\R}g\,f=\int_{\T}f$ for periodic $f$. The support $[-1,1]$ of $\hat g$ confines the aliasing in \eqref{eq:aliasing} to nearby dual lattice points.}
\label{fig:window}
\end{figure}

\begin{figure}[!t]
\centering
\includegraphics{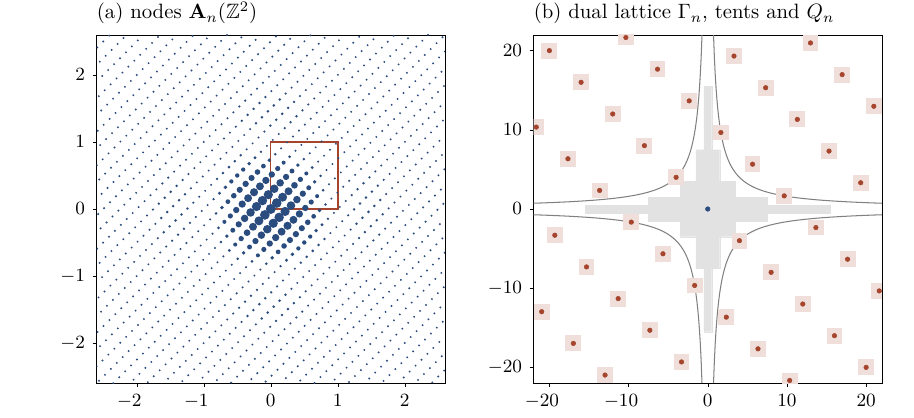}
\caption{Frolov's rule for $d=2$, $n=4$. (a) The marker area increases with the weight. The red unit square contains the nodes used by the classical rule. (b) The tents $\hat g(\cdot-\bz)$, $\bz\in\Gamma_n$, have supports $\bz+[-1,1]^2$. For $\bz\ne\bzero$ they vanish on $Q_n$, see Proposition~\ref{prop:lattice}.}
\label{fig:frolov}
\end{figure}

\paragraph{Frolov's rule with a band-limited window.}
Let $\mA=(\xi_i^{j-1})_{i,j=1}^d$ be the Vandermonde matrix of Frolov's construction \cite[(2.1)--(2.2)]{uu2016} and $\mM=(\mA^{-1})^\top$.
By (the proof of) \cite[Lem.~2.1]{uu2016} there is $\kappa=\kappa(d)>0$ with $\prod_i\abs{z_i}\ge\kappa$ for every nonzero $\bz\in \mM(\Z^d)$.
For $n\ge1$ let, as in \cite[(2.3)]{uu2016},
\[
  \mA_n\coloneqq(\kappa2^{-n})^{1/d}\mA,\qquad \mM_n\coloneqq(\mA_n^{-1})^\top,\qquad \Gamma_n\coloneqq \mM_n(\Z^d).
\]
The node set $\mA_n(\Z^d)$ is a scaled Frolov lattice, and $\Gamma_n=\{\bz\in\R^d:\bz\cdot\bx\in\Z\text{ for all }\bx\in \mA_n(\Z^d)\}$ is its dual lattice, with
\[
  \prod_i\abs{z_i}\ge2^n,\quad \bz\in\Gamma_n\setminus\{\bzero\},\qquad\text{and}\qquad
  \abs{\det \mM_n}=\frac1{\abs{\det \mA_n}}=\frac{2^n\abs{\det \mM}}{\kappa}.
\]
Other Frolov lattices, for instance those of \cite{f1976,t1993a,kouu2021,kou2017}, would do as well.
For $d=2$ the Chebyshev-type polynomial of \cite[Rem.~2.4]{uu2016} is $x^2-2$, which generates the orthogonal Chebyshev--Frolov lattice of \cite{kou2017}, see Figure~\ref{fig:frolov}.
As window we take
\[
  g(\bx)=\prod_{i=1}^d\Bigl(\frac{\sin\pi x_i}{\pi x_i}\Bigr)^2,\qquad\text{so that}\qquad
  \hat g(\by)=\int_{\R^d}g(\bx)e^{-2\pi i\bx\cdot\by}\diffd\bx=\prod_{i=1}^d(1-\abs{y_i})_+
\]
is the tent function, and both $g$ and $\hat g$ are nonnegative, see Figure~\ref{fig:window}.
In fact $g=\abs{\hat{\mathds 1}_{[0,1)^d}}^2$, and $\hat g(\by)=\abs{[0,1)^d\cap([0,1)^d+\by)}$ is the volume of the overlap of the unit cube, a fundamental domain of $\Z^d$ that represents $\T^d$, with its translate by $\by$.
For $f\in C(\T^d)$, regarded as a $1$-periodic function on $\R^d$, we define
\[
  \mathrm F_n(f)\coloneqq\abs{\det \mA_n}\sum_{\bx\in \mA_n(\Z^d)}g(\bx)f(\bx),\qquad
  \Psi_n(f)\coloneqq\mathrm F_n(f)-\int_{\T^d}f(\bx)\,\diffd\bx .
\]
Formally this is Frolov's rule \cite[(5.1)]{uu2016} applied to $g\cdot f$.
Classically, Frolov's rule is applied to functions vanishing outside the unit cube, so that only the finitely many nodes in $\mA_n(\Z^d)\cap[0,1)^d$ enter \cite[(5.1) and Rem.~5.4]{uu2016}.
Here the whole lattice $\mA_n(\Z^d)$ enters.
The window $g$ makes the rule applicable to periodic functions: since $\hat g$ vanishes at all nonzero integers (Figure~\ref{fig:window}), the Poisson summation formula gives $\sum_{\bell\in\Z^d}g(\bx+\bell)=\sum_{\bk\in\Z^d}\hat g(\bk)e_{\bk}(\bx)=1$, and hence $\int_{\R^d}g\,f=\int_{\T^d}f$.
Since $\hat g$ has compact support, $g$ does not.
We use $\mathrm F_n$ only to bound the distance in \eqref{eq:duality}, so the number of nodes is immaterial.

\begin{prop}\label{prop:lattice}
Let $n\ge1$.
The weights $\abs{\det \mA_n}g(\bx)$, $\bx\in \mA_n(\Z^d)$, are nonnegative and sum to one, so that $\abs{\Psi_n(f)}\le2\norm f_\infty$ for $f\in C(\T^d)$.
Moreover,
\begin{equation}\label{eq:aliasing}
  \Psi_n(e_{\bk})=\sum_{\bz\in\Gamma_n\setminus\{\bzero\}}\hat g(\bz-\bk)\ \ge\ 0,\qquad \bk\in\Z^d,
\end{equation}
and $\Psi_n(e_{\bk})=0$ for $\bk\in Q_n$.
Finally, with the rectangles $R_{\bs}$ of Section~\ref{sec:prelim} and $\mathbf{1}=(1,\ldots,1)$, there is an integer $b\ge1$, depending only on $d$, such that
\[
 \max_{\bk\in R_{\bs+b\mathbf{1}}\setminus Q_n}\Psi_n(e_{\bk})\ge2^{-d},\qquad \bs\in\mathcal S_n.
\]
\end{prop}
\begin{proof}
\emph{Step 1.} We show that the weights sum to one and prove \eqref{eq:aliasing}.
We use the facts on the quotient torus $G_n=\R^d/\Gamma_n$ collected in Proposition~\ref{prop:quotient} of \ref{app:harmonic}. The dual lattice of $\Gamma_n$ is $\mA_n(\Z^d)$.
Two distinct points of $[0,1)^d$ never differ by an element of $\Gamma_n$, since every nonzero $\bz\in\Gamma_n$ has a coordinate with $\abs{z_i}\ge1$.
So $[0,1)^d$ embeds into $G_n$.
Let $\Omega$ be its image and $\Omega+\bk$ the image of $[0,1)^d+\bk$, $\bk\in\Z^d$.
By Proposition~\ref{prop:quotient}\,\ref{prop:quotient-ii}, $\abs\Omega=1$, and the Fourier coefficients of $\mathds 1_\Omega$ and $\mathds 1_{\Omega+\bk}$ at $\bx\in \mA_n(\Z^d)$ are $\hat{\mathds 1}_{[0,1)^d}(\bx)$ and $e^{-2\pi i\bx\cdot\bk}\hat{\mathds 1}_{[0,1)^d}(\bx)$.
Since $\abs{\hat{\mathds 1}_{[0,1)^d}}^2=g$ and $\abs{\det \mM_n}^{-1}=\abs{\det \mA_n}$, Parseval's identity in Proposition~\ref{prop:quotient}\,\ref{prop:quotient-i} gives
\[
  \abs{\det \mA_n}\sum_{\bx\in \mA_n(\Z^d)}g(\bx)=\abs\Omega=1 ,
\]
so the series converges, the weights are nonnegative and sum to one, and $\abs{\mathrm F_n(f)}\le\norm f_\infty$.
For $\mathds 1_\Omega$ and $\mathds 1_{\Omega+\bk}$ it gives
\[
  \mathrm F_n(e_{\bk})=\abs{\det \mA_n}\sum_{\bx\in \mA_n(\Z^d)}g(\bx)e^{2\pi i\bx\cdot\bk}=\langle\mathds 1_\Omega,\mathds 1_{\Omega+\bk}\rangle_{L_2(G_n)}=\abs{\Omega\cap(\Omega+\bk)} .
\]
A point of $[0,1)^d$ lies in $\Omega+\bk$ if and only if it lies in $[0,1)^d+\bk+\bz$ for some, necessarily unique, $\bz\in\Gamma_n$.
Hence, by the symmetry of $\Gamma_n$ and $\hat g$,
\[
  \mathrm F_n(e_{\bk})=\sum_{\bz\in\Gamma_n}\abs{[0,1)^d\cap([0,1)^d+\bk+\bz)}=\sum_{\bz\in\Gamma_n}\hat g(\bz-\bk),
\]
a finite sum.
Since $\hat g(-\bk)=1$ for $\bk=\bzero$ and $\hat g(-\bk)=0$ otherwise, the term $\bz=\bzero$ is $\int_{\T^d}e_{\bk}$, and \eqref{eq:aliasing} follows.
This is the analogue of Frolov's error formula \cite[(5.2)]{uu2016} for $g\,e_{\bk}$, and its aliasing terms are nonnegative because $\hat g\ge0$.

\emph{Step 2.} We show $\Psi_n(e_{\bk})=0$ for $\bk\in Q_n$.
If $\bk\in R_{\bs}$, $\abs{\bs}_1\le n$, and $\hat g(\bz-\bk)>0$ for some $\bz\in\Gamma_n$, then $\abs{z_i-k_i}<1$ for every $i$.
Since $\abs{z_i}<\abs{k_i}+1\le2^{s_i}$, we have $\prod_i\abs{z_i}<2^n$.
Thus $\bz=\bzero$, and $\Psi_n(e_{\bk})=0$ by \eqref{eq:aliasing}.

\emph{Step 3.} We prove the last claim.
Choose $b$ with $2^{(b-1)d}>\abs{\det \mM}/\kappa$.
For $\bs\in\mathcal S_n$ the box $\prod_i(-2^{s_i+b-1},2^{s_i+b-1})$ is convex, symmetric about the origin and has volume $2^d2^{n+(b-1)d}>2^d\abs{\det \mM_n}$.
Hence, by Minkowski's theorem, Proposition~\ref{prop:quotient}\,\ref{prop:quotient-iii}, it contains a nonzero $\bz\in\Gamma_n$, that is, $\abs{z_i}<2^{s_i+b-1}$ for all $i$.
Round each $z_i$ to a nearest integer $k_i$.
Then $\bk\in R_{\bs+b\mathbf{1}}$ and, by \eqref{eq:aliasing}, $\Psi_n(e_{\bk})\ge\hat g(\bz-\bk)\ge2^{-d}$.
By Step~2, $\bk\notin Q_n$.
\end{proof}

\paragraph{Proof of the lower bound in Theorem~\ref{thm:hc}.}
\emph{Step 1.} We construct $f$ as a superposition of cosines.
For each $n\ge1$ and $\bs\in\mathcal S_n$ choose $\bk_{\bs}\in R_{\bs+b\mathbf 1}\setminus Q_n$ with $\Psi_n(e_{\bk_{\bs}})\ge2^{-d}$, which is possible by Proposition~\ref{prop:lattice}.
Put
\[
  f(\bx)=\sum_{m\ge1}2^{-rm}\sum_{\bs\in\mathcal S_m}\cos(2\pi\bk_{\bs}\cdot\bx).
\]
The cosines make $f$ real.
The series converges absolutely in $C(\T^d)$, since $S_m\lesssim m^{d-1}$.

\emph{Step 2.} We show $\norm f_{\bH^{r,\delta}_\infty}\lesssim1$, hence $\norm f_{\Hr}\lesssim1$ by Lemma~\ref{lem:dirichlet}.
Since $\rho(\bt)=-\rho(\bt)$, each cosine lies in a single Dirichlet block, namely $\delta_{\bt}$ with $\pm\bk_{\bs}\in\rho(\bt)$.
Then $\bt\le\bs+b\mathbf 1$, since $\bk_{\bs}\in R_{\bs+b\mathbf 1}$, and $\abs{\bt}_1>\abs{\bs}_1$, since $\bk_{\bs}\notin Q_{\abs{\bs}_1}$.
So, for given $\bt$, only indices $\bs\ge\bt-b\mathbf 1$ with $\abs{\bs}_1<\abs{\bt}_1$ contribute, at most $(db+1)^d$ many, each with amplitude $2^{-r\abs{\bs}_1}\le2^{-r(\abs{\bt}_1-db)}$.
Hence $\norm{\delta_{\bt}f}_\infty\lesssim2^{-r\abs{\bt}_1}$.

\emph{Step 3.} We bound $E_{Q_n}(f)_\infty$ from below.
Fix $n\ge1$.
By \eqref{eq:aliasing} and the symmetry of $\Gamma_n$ and $\hat g$ we have $\Psi_n(e_{-\bk})=\Psi_n(e_{\bk})$, so $\Psi_n(\cos(2\pi\bk\cdot\,\cdot\,))=\Psi_n(e_{\bk})\ge0$ for every $\bk\in\Z^d$.
Since $\Psi_n$ is continuous on $C(\T^d)$ by Proposition~\ref{prop:lattice}, we may apply it termwise.
Dropping all levels $m\ne n$, which contribute nonnegative terms, and using \eqref{eq:duality} with $\mathrm Q=\mathrm F_n$, we get
\[
  2E_{Q_n}(f)_\infty
  \ge \Psi_n(f)
  \ge 2^{-rn}\sum_{\bs\in\mathcal S_n}\Psi_n(e_{\bk_{\bs}})
  \ge 2^{-rn-d} S_n\gtrsim2^{-rn}n^{d-1} .
\]
After normalization $f$ lies in the unit ball of $\Hr$, which gives the lower bounds in \eqref{eq:rate} and for the single function $f$.
\qed

\begin{rem}[Riesz products in higher dimensions]\label{rem:riesz}
Sickel and Ullrich stated \eqref{eq:rate} in every dimension, as the case $p=\infty$ of \cite[Cor.~3]{su2006} (preprint version of \cite{su2007}).
For $d\ge3$ their lower bound is not proved.
It tests $F_m-t$, for polynomials $t$ with frequencies in the hyperbolic cross $H(dm-1,d,1)$ of that paper, against the Riesz product
\[
  \Phi_m=\prod_{\abs{\bell}_1=m}(1+C_{\bell})-1,\qquad F_m=\sum_{\abs{\bell}_1=m}C_{\bell},\qquad C_{\bell}(\bx)=\prod_{i=1}^d\cos(2^{d\ell_i}x_i),
\]
in the $2\pi$-periodic notation of \cite[(38)--(39)]{su2006}.
It uses that $\Phi_m-F_m$ has no frequencies in $H(dm,d,1)$, so that $\langle F_m-t,\Phi_m\rangle=\norm{F_m}_2^2$, and that $\norm{\Phi_m}_1\le2$ because the nonnegative function $1+\Phi_m$ has mean one \cite[Lem.~17]{su2006}.
Both hold for $d=2$, where distinct $\bell,\bell'$ with $\abs{\bell}_1=\abs{\bell'}_1$ differ in both coordinates.
For $d\ge3$ and $m\ge d+3$ the frequency condition fails, and with it the premise that $1+\Phi_m$ has mean one, so the argument no longer gives $\norm{\Phi_m}_1\le2$.
The six permutations of the first three entries of $(1,2,m-d,1,\ldots,1)$ give $C_{\bell}$ whose product is nonnegative with positive mean, and no other term of the expansion can cancel it.
Hence $\Phi_m-F_m$ has a positive constant term, and the mean of $1+\Phi_m$ exceeds one.
\end{rem}

	\section{Comparison with other widths and sampling results}\label{sec:remarks}

\paragraph{Small smoothness and finite $p$.}
For $d\ge2$, $1<p<\infty$ and $r>\max\{1/p,1/2\}$, sparse grids corrected by digital nets give optimal explicit sampling recovery of the Sobolev spaces $\mathbf W^r_p$ of dominating mixed smoothness in $L_p$, see \cite{knu2026a}.
The blending argument of \cite[Prop.~24 and Cor.~25]{knu2026a} carries over to $\bH^r_p$ with $r>\max\{1/p,1/2\}$.
For $\max\{1/p,1/2\}<s<\min\{1,r\}$, \cite[Thms.~4.6 and 5.14]{bu2017} bound the residual of trigonometric sparse-grid interpolation of level $N$ in $\mathbf W^s_p$ by $2^{-(r-s)N}N^{(d-1)\max\{1/p,1/2\}}$ on the unit ball of $\bH^r_p$, and the Haar sampling algorithm applied to this residual contributes the factor $2^{-sN}$.
This gives
\[
  \glin_m(\bH^r_p)_p\ \asymp\ m^{-r}(\log m)^{(d-1)(r+\max\{1/p,1/2\})}.
\]
This is the order of the linear widths $\lambda_m(\bH^r_p)_p$, see \cite[Thm.~4.5.2]{dtu2018}.
On the sparse grid, linear algorithms lose the factor $(\log m)^{(d-1)\min\{1-1/p,1/2\}}$, see \cite[Thm.~5.1(i)]{du2015} and, for $\mathbf W^r_p$, \cite[Cor.~4.2]{d2018}.
At the endpoint $p=\infty$ the optimal exponent jumps.
For fixed $r>1/2$ it equals $(d-1)(r+1/2)$ for every $2\le p<\infty$, whereas Theorem~\ref{thm:main} gives $(d-1)(r+1)$ at $p=\infty$.
Thus at $p=\infty$ the full sparse-grid exponent is unavoidable even when the nodes can be chosen freely.

For $2<p<\infty$ and $1/p<r\le1/2$, integration of a linear recovery algorithm yields a cubature rule with at most the same error.
Thus \cite[Thm.~4.1]{du2015}, \cite[Thm.~8.2.3]{dtu2018} give
$\glin_m(\bH^r_p)_p\gtrsim m^{-r}(\log m)^{d-1}$.
For $r<1/2$ this exceeds the continuation of the large-smoothness rate.
In $L_\infty$ there is no such transition, since Theorems~\ref{thm:main} and~\ref{thm:hc} hold with the same rate for all $r>0$.

\paragraph{Sparse recovery in $L_\infty$.}
Nonlinear decoders such as square-root Lasso, or greedy decoders such as orthogonal matching pursuit (OMP) and weak orthogonal matching pursuit (WOMP) \cite{dt2023}, can adapt to sparse trigonometric representations of individual functions \cite{mpu2026,mnpsu2027}.
For the uniform norm, the estimate in \cite[Thm.~3]{mpu2026} carries a factor $\sqrt n$ in front of the best $n$-term error.
For $M,n\in\N$ and $m\ge C\,d\,n(\log(n+1))^2\log(D+1)$ points drawn i.i.d.\ uniformly from the grid of mesh $1/D$, $D=(2d+1)M$, with high probability the square-root Lasso decoder $R_m$ with parameter $\lambda\asymp\sqrt n$ satisfies
\[
  \norm{f-R_m(f)}_\infty
  \le C\sqrt n\,\Bigl(\sigma_n(f)_\infty+E_{[-M,M]^d}(f)_\infty\Bigr),
  \qquad f\in C(\T^d),
\]
where $E_{[-M,M]^d}(f)_\infty$ is the error of best uniform approximation by trigonometric polynomials with frequencies in $[-M,M]^d$ and
\[
  \sigma_n(f)_\infty\coloneqq\inf_{\substack{J\subset\Z^d\\ \#J\le n}}\ \inf_{(c_{\bk})}\Bigl\|f-\sum_{\bk\in J}c_{\bk}e_{\bk}\Bigr\|_\infty
\]
is the best $n$-term approximation error with respect to the trigonometric system.
On the unit ball of $\Hr$ we have $\sigma_n(\Hr)_\infty\lesssim n^{-r}(\log n)^{(d-1)(r+1/2)+1/2}$ for $r>1/2$, by the embedding into $\bH^r_p$, $2\le p<\infty$, and \cite[Thm.~7.5.11]{dtu2018}, while the second term is negligible if $M=n^a$ with $a\ge1$, cf.\ \cite[Cor.~1]{mpu2026} for this argument with other spaces.
With $m\asymp n(\log n)^3$ the bound is then of order $m^{-r+1/2}$ up to logarithmic factors, a power $m^{1/2}$ worse than Smolyak's algorithm.
By Theorem~\ref{thm:main}, no algorithm can improve on Smolyak sampling in the order of the worst-case error on the unit ball of $\Hr$.
For an individual function, however, the situation is different, since square-root Lasso is instance optimal and its error bound depends on the best $n$-term error of the function, see \cite[Rem.~5.2]{mnpsu2027}.

\paragraph{Sampling recovery in $L_2$ and other norms.}
In $L_2$ the picture is different.
For the Sobolev spaces $\mathbf W^r_2$ of dominating mixed smoothness with $r>1/2$, least squares from random points, subsampled to the order of the dimension, attains the order $m^{-r}(\log m)^{(d-1)r}$ of the linear widths \cite{ku2021,nsu2022,dku2023,cdku2026}, see \cite{du2015}.
For every compact $F\subset C(\T^d)$, Temlyakov \cite{t2021} proved $\glin_{bm}(F)_2\le B\,d_m(F)_\infty$ with absolute constants $b,B>0$.
With \eqref{eq:kolm} this gives
\[
  \glin_m(\Hr)_2\lesssim m^{-r}(\log m)^{(d-1)(r+1/2)+1/2},\qquad d\ge3,\ r>1/2.
\]
This bound is not constructive, since the point sets in \cite{t2021} are obtained by subsampling in a near-optimal subspace for $d_m$, and no explicit such subspace is known.
The embedding $\Hr\hookrightarrow\bH^r_2$ and \cite[Cor.~19]{kpuu2027} even give $\glin_m(\Hr)_2\lesssim m^{-r}(\log m)^{(d-1)(r+1/2)}$ for $r>1/2$.
For $0<r<1/2$ and $d\ge2$, Temlyakov and T.~Ullrich \cite[Sect.~7]{tu2022} obtained $m^{-r}(\log m)^{d-1}\lesssim\glin_m(\Hr)_2\lesssim m^{-r}(\log m)^{d-1+r}$, where the lower bound comes from numerical integration.
Linear algorithms on sparse grids cannot do better than $m^{-r}(\log m)^{(d-1)(r+1)}$ in $L_2$, see \cite{du2015} and \cite[Sect.~5]{tu2021}.
Hence for $d\ge3$ Smolyak's algorithm is not optimal in $L_2$, in contrast to Theorem~\ref{thm:main} in $L_\infty$.

Least squares also gives bounds in $L_\infty$, see \cite{kpuu2026,kpuu2027}, and we use them for the numerics in Section~\ref{sec:num}.
On the unit ball of $\Hr$ they do not help, since the factor $\sqrt n$ for an $n$-dimensional subspace is compensated only by additional smoothness in $L_2$, as for the test function in Section~\ref{sec:num}.
For $\mathbf W^r_2$ with $r>1/2$, Smolyak's algorithm is optimal in $L_\infty$ as well, as Temlyakov showed \cite{t1993b}, see \cite[Thm.~5.4.1(iii)]{dtu2018}.
There $c_m(\mathbf W^r_2)_\infty=\lambda_m(\mathbf W^r_2)_\infty\asymp\glin_m(\mathbf W^r_2)_\infty\asymp m^{-(r-1/2)}(\log m)^{(d-1)r}$ in every dimension.
Using constant oversampling, Neumayer and T.~Ullrich \cite{nu2026} extended this to reproducing kernel Hilbert spaces, where kernel interpolation at kernel $D$-optimal designs attains the order of the linear widths in $L_\infty$.

	\section{Numerical experiments}\label{sec:num}

Theorem~\ref{thm:main} concerns worst-case errors.
To compare the methods on a single function, we take $d\in\{2,3\}$, $r=1$ and the tensor product function
\[
  f(\bx)=f_1^{\otimes d}(\bx)=\prod_{i=1}^d f_1(x_i),\qquad \bx\in\T^d,
\]
with
\[
  f_1(x)=\frac{15}{4\sqrt3}\,5^{3/4}\max\bigl\{0.2-(x\bmod1-0.5)^2,0\bigr\},
\]
where the prefactor ensures $\norm{f_1}_2=1$.
The function $f_1$ is Lipschitz and has kinks at $1/2\pm 5^{-1/2}$.
Taking a second difference across a kink gives $\norm{\Delta_h^2f_1}_\infty\asymp\abs h$ as $h\to0$.
Hence $f_1\in\bH^1_\infty(\T)$, and since the mixed differences of a tensor product factorize, $\norm{\Delta^{2,e}_{\bh}f}_\infty=\prod_{i\in e}\norm{\Delta^2_{h_i}f_1}_\infty\prod_{i\notin e}\norm{f_1}_\infty$.
Thus $f\in\bH^1_\infty$ and $f\notin\bH^{1+\varepsilon}_\infty$ for every $\varepsilon>0$.

We implement $T_n$ with the de la Vall\'ee Poussin sampling operators $U_j=R_{2^j}$ of Section~\ref{sec:intro} by the combination formula
\[
  T_n=\sum_{q=n-d+1}^{n}(-1)^{n-q}\binom{d-1}{n-q}\sum_{\bj\in\N_0^d,\ \abs{\bj}_1=q}U_{j_1}\otimes\cdots\otimes U_{j_d},
\]
see \cite[Ch.~5]{dtu2018}.
Each tensor product term uses only the values of $f$ on the grid $X_{j_1}\times\cdots\times X_{j_d}$.
A $d$-dimensional FFT of these values gives the discrete Fourier coefficients, which we multiply in each coordinate by the de la Vall\'ee Poussin multiplier, equal to $1$ for $\abs{k_i}\le2^{j_i}$ and decaying linearly to $0$ for $2^{j_i}<\abs{k_i}<2^{j_i+1}$.
Hence $T_nf$ is obtained exactly as a trigonometric polynomial with frequencies in $Q_{n+d}$, at cost $\mathcal O(m_n\log m_n)$.
Since the grids $X_j$ are nested, with $4$ nodes at level $0$ and $2^{j+1}$ new nodes at level $j\ge1$, the number of samples is $m_n=\sum_{\abs{\bj}_1\le n}\prod_{i=1}^d\#(X_{j_i}\setminus X_{j_i-1})$.

For comparison we use unweighted least squares on $\mathcal T(Q_n)$ from i.i.d.\ random points \cite{kuv2021}, with one trial for $m=\lceil\#Q_n\log\#Q_n\rceil$ and five independent trials for $m=2\#Q_n$, see \cite{mpu2026} for a comparison of such sampling designs and \cite{emu2026} for sparse grids and random points in high dimensions.
For efficiency the first $d-1$ coordinates of the points are uniform on $\T^{d-1}$ and the last is uniform on a fine grid (mesh $2^{-14}$ for $d=2$ and $2^{-n-3}$ for $d=3$), and we solve the normal equations by conjugate gradients.
Both approximants are trigonometric polynomials, which we evaluate by FFT on a $4096^2$ grid ($8192^2$ for $T_n$), adding the kink locations to each coordinate grid.
For $d=3$ we use levels up to $8$ and a $256^3$ grid together with finer grids on the planes and lines through the kinks.
The errors are maxima over these point sets and hence lower estimates of the uniform error.

\begin{figure}[!ht]
\centering
\includegraphics{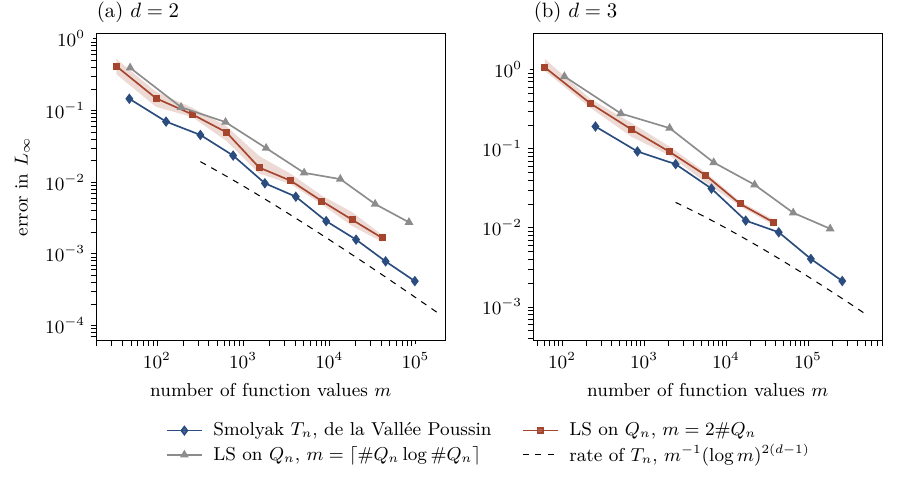}
\caption{Maximum errors on the evaluation grids for $f=f_1^{\otimes d}$.
For least squares with $m=2\#Q_n$ the curve shows the geometric mean over five point sets and the shaded band spans the observed range.}\label{fig:num}
\end{figure}
\FloatBarrier

Figure~\ref{fig:num}(a) compares errors at similar sampling budgets.
For example, $T_n$ gives $7.8\cdot10^{-4}$ with $45\,056$ samples, compared with $1.7\cdot10^{-3}$ for least squares with $40\,962$ samples ($m=2\#Q_n$).
For $T_n$ the ratio of the error to $m^{-1}(\log m)^2$ ranges from $0.307$ to $0.327$ (rounded) for $n=7,\ldots,10$.
In $d=3$ the error of least squares with $m=2\#Q_n$ is $1.3$ to $1.7$ times that of $T_n$ at the same number of samples ($n=4,\dots,8$, interpolating $T_n$ linearly in log--log coordinates).

Least squares and $T_n$ show almost the same rate here because of the regularity of $f$.
Since $\abs{\widehat{f_1}(k)}\lesssim\abs k^{-2}$, we have $\norm{\delta_{\bs}f}_2\lesssim2^{-3\abs{\bs}_1/2}$, so $f$ lies in the mixed Nikol'skii space $\bH^{3/2}_2$, while it has only smoothness $1$ in $L_\infty$.
Let $A_m$ denote least squares on $\mathcal T(Q_n)$ from $m$ samples, and $S_{Q_n}$ the Fourier partial sum on $Q_n$, that is, the orthogonal projection onto $\mathcal T(Q_n)$ in $L_2$.
Since the Christoffel function of $\mathcal T(Q_n)$ is constant equal to $\#Q_n$, the lifting lemma \cite[Lem.~9]{kpuu2027} gives
\[
  \norm{f-A_mf}_\infty\le\norm{f-S_{Q_n}f}_\infty+\sqrt{\#Q_n}\,\norm{S_{Q_n}f-A_mf}_2 .
\]
The first term is harmless, since the Nikol'skii inequality on the blocks gives $\norm{\delta_{\bs}f}_\infty\le2^{\abs{\bs}_1/2}\norm{\delta_{\bs}f}_2\lesssim2^{-\abs{\bs}_1}$, hence $\norm{f-S_{Q_n}f}_\infty\le\sum_{\abs{\bs}_1>n}\norm{\delta_{\bs}f}_\infty\lesssim2^{-n}n^{d-1}$.
In the second term the factor $\sqrt{\#Q_n}$ uses up the additional smoothness $1/2$ in $L_2$, and \cite[Cor.~19]{kpuu2027} with $p=2$, $r=3/2$ and $q=\infty$ yields, for suitable point sets,
\[
  \norm{f-A_mf}_\infty\lesssim m^{-1}(\log m)^{2(d-1)},\qquad m\asymp\#Q_n,
\]
which is the rate of $T_n$ for $r=1$.
With $m\asymp\#Q_n$ suitable points and weights are constructed in \cite[Thm.~21]{cdku2026}, for weighted least squares on the smooth hyperbolic cross, see \cite[Ex.~29]{cdku2026}.
For $m\asymp\#Q_n\log\#Q_n$ i.i.d.\ uniform points the bound holds with high probability \cite[Rem.~2]{kpuu2027}, which costs one logarithm, $m^{-1}(\log m)^{2d-1}$, and constructive subsampling \cite{bsu2023,s2026} reduces this loss.
This additional logarithm is consistent with Figure~\ref{fig:num}.
At equal $\#Q_n$, least squares with $m=\lceil\#Q_n\log\#Q_n\rceil$ samples has an error between about $40\,\%$ smaller and $6\,\%$ larger than with $m=2\#Q_n$, so the extra samples mainly shift the curve by the factor $\frac12\log\#Q_n$ in $m$.
Compared with $T_n$ at the same number of samples, the error ratio ranges from about $2$ to $5.8$ for $d=2$ ($n=3,\dots,9$) and from $2.3$ to $3.6$ for $d=3$ ($n=3,\dots,8$).
For $m=2\#Q_n$ we use the random points without subsampling.
This is not covered by the theory, since $m=2\#Q_n$ is below the sample size $m\gtrsim\#Q_n\log\#Q_n$ for which \cite{kpuu2027} proves the error bound with high probability.
Empirically, the error ratio to $T_n$ stays between $1.3$ and $2$.

	\appendix
\renewcommand{\thesection}{Appendix \Alph{section}}
\section{Tools from abstract harmonic analysis}\label{app:harmonic}

We collect the few facts on lattices and quotient tori used in the proof of Proposition~\ref{prop:lattice}.
Part~\ref{prop:quotient-i} of Proposition~\ref{prop:quotient} below reduces to Fourier series on $\T^d$ by a linear change of variables.
These facts are the simplest instances of the harmonic analysis on locally compact abelian groups, see \cite[Ch.~4]{f1995}: $G=\R^d/\Gamma$ is a compact abelian group, its dual group is the annihilator $\Gamma^\perp$ of $\Gamma$, and \ref{prop:quotient-i} of the proposition below is the Plancherel theorem for $G$.

\begin{defi}\label{def:lattice}
A \emph{lattice} is a set $\Gamma=\mM(\Z^d)$ with an invertible matrix $\mM\in\R^{d\times d}$.
Its \emph{dual lattice} is
\[
  \Gamma^\perp\coloneqq\{\bx\in\R^d:\ \bx\cdot\bz\in\Z\text{ for all }\bz\in\Gamma\}=(\mM^{-1})^\top(\Z^d).
\]
\end{defi}
The parallelepiped $D=\mM[0,1)^d$ is a fundamental domain: every $\by\in\R^d$ has a unique representation $\by=\bu+\bz$ with $\bu\in D$ and $\bz\in\Gamma$.
Its volume is $\abs D=\abs{\det \mM}$.
For $\mM=\mI$ we have $\Gamma = \Gamma^\perp=\Z^d$ and $D=[0,1)^d$.

The quotient $G=\R^d/\Gamma$ identifies points that differ by an element of $\Gamma$.
Functions on $G$ are the $\Gamma$-periodic functions on $\R^d$, and we integrate them over $D$, so that $G$ has total mass $\abs{\det \mM}$.
For $\Gamma=\Z^d$ this is the torus $\T^d$ with its normalized Lebesgue measure.
For $\bx\in\Gamma^\perp$ the exponential $\chi_{\bx}(\by)=e^{2\pi i\bx\cdot\by}$ is $\Gamma$-periodic in $\by$, and we define the Fourier coefficients of $\phi\in L_1(G)$ by
\[
  \hat\phi(\bx)\coloneqq\int_D\phi(\by)\,e^{-2\pi i\bx\cdot\by}\diffd\by,\qquad \bx\in\Gamma^\perp.
\]

\begin{prop}\label{prop:quotient}
Let $\Gamma=\mM(\Z^d)$ be a lattice and $G=\R^d/\Gamma$.
\begin{enumerate}[label=\textup{(\roman*)}]
\item\label{prop:quotient-i} The functions $\abs{\det \mM}^{-1/2}\chi_{\bx}$, $\bx\in\Gamma^\perp$, form an orthonormal basis of $L_2(G)$.
In particular, Parseval's identity
\[
  \langle\phi,\psi\rangle_{L_2(G)}=\frac1{\abs{\det \mM}}\sum_{\bx\in\Gamma^\perp}\hat\phi(\bx)\overline{\hat\psi(\bx)}
\]
holds for $\phi,\psi\in L_2(G)$.
\item\label{prop:quotient-ii} Let $K\subset\R^d$ be measurable such that no two distinct points of $K$ differ by an element of $\Gamma$.
Then the projection $\R^d\to G$ is injective on $K$, its image has measure $\abs K$, and $\abs K\le\abs{\det \mM}$.
For $\phi\in L_1(\R^d)$ vanishing outside $K$, the function on $G$ that equals $\phi$ on the image of $K$ and $0$ elsewhere has the Fourier coefficients $\hat\phi(\bx)=\int_{\R^d}\phi(\by)e^{-2\pi i\bx\cdot\by}\diffd\by$, $\bx\in\Gamma^\perp$.
\item\label{prop:quotient-iii} \textup{(Minkowski's theorem \cite{m1896}, see also \cite[Ch.~III]{c1959})}
Every convex set $K\subset\R^d$ that is symmetric about the origin and has $\abs K>2^d\abs{\det \mM}$ contains a nonzero point of $\Gamma$.
\end{enumerate}
\end{prop}
\begin{proof}
(i) The substitution $\by=\mM\bu$ maps $[0,1)^d$ onto $D$ with Jacobian $\abs{\det \mM}$, and turns $\Gamma$-periodic functions into $\Z^d$-periodic functions, that is, functions on $\T^d$.
It maps $\chi_{\bx}$ to $e^{2\pi i(\mM^\top\bx)\cdot\bu}$, and $\mM^\top$ maps $\Gamma^\perp$ bijectively onto $\Z^d$.
So \ref{prop:quotient-i} is the completeness of the trigonometric system in $L_2(\T^d)$ together with Parseval's identity for Fourier series, rescaled by $\abs{\det \mM}$.

(ii) Injectivity is the assumption.
The sets $K\cap(D+\bz)$, $\bz\in\Gamma$, partition $K$, and their translates $K\cap(D+\bz)-\bz\subset D$ are pairwise disjoint by injectivity.
Hence the image of $K$ has measure $\abs K$, and $\abs K\le\abs D=\abs{\det \mM}$.
The last claim follows from the same decomposition, since $\chi_{\bx}$ is $\Gamma$-periodic.

(iii) Since $\abs{\frac12K}>\abs{\det \mM}$, by \ref{prop:quotient-ii} the set $\frac12K$ contains two distinct points $\bx,\by$ with $\bx-\by\in\Gamma$.
By symmetry and convexity, $\bx-\by=\frac12(2\bx)+\frac12(-2\by)$ lies in $K$.
\end{proof}

	\paragraph{Acknowledgment.}
	TU is supported by the German Research Foundation (DFG) with grant Ul403/4-1.
	Several of the presented relations were developed with the
	assistance of LLMs by Anthropic and OpenAI. Additional verification, presentation and writing were carefully carried out by the authors. The authors take full responsibility for the content of this paper.

	{\small\emergencystretch=1.5em
		\printbibliography
	}
\end{document}